\documentclass[11pt]{article}
\usepackage[T1]{fontenc}
\usepackage{lmodern}
\usepackage[a4paper,margin=26mm]{geometry}
\usepackage{amsmath,amssymb,amsthm,mathtools,titlesec}
\usepackage{microtype}
\usepackage[numbers,sort&compress]{natbib}
\usepackage{xcolor}
\usepackage[hidelinks]{hyperref}
\titleformat{\section}{\normalfont\Large\bfseries}{\thesection}{1em}{}
\titleformat{\subsection}{\normalfont\large\bfseries}{\thesubsection}{1em}{}
\titlespacing*{\section}{0pt}{2.4ex plus .5ex minus .2ex}{1.2ex plus .2ex}
\titlespacing*{\subsection}{0pt}{2ex plus .4ex minus .2ex}{1ex plus .2ex}
\allowdisplaybreaks[1]
\newtheorem{theorem}{Theorem}[section]
\newtheorem{lemma}[theorem]{Lemma}
\newtheorem{corollary}[theorem]{Corollary}
\newtheorem{proposition}[theorem]{Proposition}
\newcommand{\D}{\mathbb D}
\newcommand{\HH}{\mathbb H}
\newcommand{\CC}{\mathbb C}
\newcommand{\R}{\mathbb R}
\newcommand{\Om}{\Omega}
\newcommand{\eps}{\varepsilon}
\newcommand{\ol}{\overline}
\newcommand{\tr}{\operatorname{tr}}
\newcommand{\ac}{\operatorname{arcosh}}
\newcommand{\real}{\operatorname{Re}}
\newcommand{\im}{\operatorname{Im}}
\newcommand{\dd}{\,\mathrm d}
\title{The Second Goldberg Constant\\and Its Extremal Functions}
\author{
  Xiang Ji\textsuperscript{1}, Long Wang\textsuperscript{2}, Wensheng Yu\textsuperscript{1}\\[0.55em]
  {\normalsize \textsuperscript{1}\,School of Electronic Engineering,}\\
  {\normalsize Beijing University of Posts and Telecommunications, Beijing 100876, China}\\[0.15em]
  {\normalsize \textsuperscript{2}\,Center for Systems and Control, College of Engineering,}\\
  {\normalsize Peking University, Beijing 100871, China}
}
\date{}
\hypersetup{pdfauthor={Xiang Ji, Long Wang, Wensheng Yu},pdftitle={The Second Goldberg Constant and Its Extremal Functions}}
\begin{document}
\maketitle
\vspace{-1.4em}
\begin{abstract}
How small a closed disk centered at the origin can contain all the zeros and $1$-points of a holomorphic function in the unit disk if their total multiplicities are finite, positive and unequal? This question arises in the study of simultaneous stabilization of linear systems through holomorphic interpolation and avoidance. We prove the conjecture of Bergweiler and Eremenko that the least radius $A_2$ equals the radius $\mu$ of their two-puncture covering. We express $A_2$ in terms of harmonic measure and classify all extremal functions. A monodromy argument on an outer annulus and a Dirichlet energy estimate for radial slits leave three possible pairs of multiplicities, up to interchange. We estimate logarithmic derivatives and count the same critical points in two ways to reduce the list to $(2,1)$. A holomorphic variation at a critical point then forces the two zeros of every minimizer to coalesce. We solve the unrestricted and real-symmetric three-point problems and prove $A_2<t_*$, where $t_*$ is the critical disk parameter in the Belgian chocolate problem of simultaneous stabilization. For rational functions of any prescribed degree $n\ge2$, we also give a finite algebraic procedure for determining the three normalized extremal constants and deciding their attainment. The main theorem, the three corollaries and the fixed-degree proposition have been formally verified in Lean~4.
\end{abstract}
\noindent\textbf{Keywords.} Goldberg constants, extremal functions, covering maps, harmonic measure, simultaneous stabilization, formal verification.

\section{Introduction and main result}
\subsection{Historical background and connections with simultaneous stabilization}

Goldberg \cite{Gold} asked how closely the zeros, $1$-points and poles of a meromorphic function in a disk can cluster when their three total multiplicities are finite and pairwise distinct. For a holomorphic function the pole count is zero. The remaining counts must therefore be positive and unequal. The sharp radius in this case is the second Goldberg constant $A_2$.

Outside the disk containing these points the function omits $0$ and $1$. This observation connects the problem with maps of annuli into the twice-punctured plane. Jenkins \cite{Jenkins} studied the annular problem. Blondel, Rupp and Shapiro \cite{BRS} and Batra \cite{Batra} obtained successive lower bounds for $A_2$. Bergweiler and Eremenko \cite{BE} determined the annular constant $A_0$ and used hyperbolic lengths to sharpen the lower bound for $A_2$. They also constructed a covering attaining the least radius among functions whose zeros occupy one position and whose $1$-points occupy one other position. They conjectured that allowing either set to split does not decrease the minimum.

The problem of simultaneous stabilization asks whether a single controller can stabilize several given plants. In some of Blondel's examples \cite{Blondel}, constraints on the controller lead to interpolation and avoidance conditions on a function in the unit disk. The Belgian chocolate problem illustrates the connection. In its disk formulation, a real-symmetric holomorphic function must have a simple zero at $0$ and simple $1$-points at $\pm it$, with no other preimages of $0$ or $1$. How small can $t$ be? If we allow the points to move and retain only their total multiplicities, we obtain a special case of Goldberg's extremal problem.

Guan, Wang, Xia, Yang, Yu and Zeng \cite{Champagne} solved the generalized champagne problem by complex analysis. Guan, He, Wang and Yu \cite{Guan} surveyed the champagne, Belgian chocolate and whisky problems. Eremenko \cite{Avoid} explained the role of holomorphic avoidance and Goldberg's constants in simultaneous stabilization. In their survey of open problems on simultaneous stabilization of linear systems, Li, Wang and Yu \cite[pp.~293--294]{Li} recorded the bound $t_*\ge A_2$ for the least feasible disk parameter $t_*$ and stated the conjecture $A_2=\mu$ of Bergweiler and Eremenko as Conjecture~1.

Eremenko \cite{Questions} formulated four related extremal problems. The first two concern holomorphic functions with one simple zero and two $1$-points counted with multiplicity, first without and then with the assumption of real symmetry. In our previous work \cite{BC}, we solved the third problem, in which the positions of these points are prescribed. The fourth asks for the corresponding extrema among rational functions of prescribed degree.

We prove the conjecture of Bergweiler and Eremenko, solve the first two problems and sharpen the comparison in \cite{Li} to $A_2<t_*$ (Corollary~\ref{cor:chocolate}). We also establish the effective algebraic solvability of the fourth problem (Proposition~\ref{prop:prescribed}).

\subsection{The second Goldberg constant}
Write $\D=\{z\in\CC:|z|<1\}$, $\HH=\{\im z>0\}$ and $\Om=\CC\setminus\{0,1\}$. For $f$ holomorphic in $\D$, let $N_j(f)$ count the zeros of $f-j$ in $\D$ with multiplicity. Put
\[
 F_2=\{f\in\mathcal O(\D):0<N_0(f),N_1(f)<\infty,\ N_0(f)\ne N_1(f)\},
 \qquad
 \rho(f)=\max_{f(z)\in\{0,1\}}|z|.
\]
We call these preimages the marks. The center in the definition of $\rho$ is fixed at zero. The quantity to be determined is
\[
 A_2=\inf_{f\in F_2}\rho(f).
\]
We use the Euclidean radius throughout the definition of $A_2$. In the metric of curvature $-1$, a disk of Euclidean radius $r$ centered at zero has hyperbolic radius $2\operatorname{artanh}r$. We use this conversion in Section~\ref{problems}.

Normalize the modular covering $\lambda:\HH\to\Om$ so that the cusps $\infty,0,1$ map to $0,1,\infty$, respectively. Its deck group is $\Gamma(2)$, the group of integral determinant-one matrices congruent to the identity modulo $2$, taken modulo $\{\pm I\}$. The positive generators about $0$ and $1$ act projectively by
\[
 A=\begin{pmatrix}1&2\\0&1\end{pmatrix},\qquad
 B=\begin{pmatrix}1&0\\-2&1\end{pmatrix}.
\]
Following \cite[pp.~5--6 of the preprint]{BE}, let $h$ be the filled covering corresponding to $\langle A^2,B\rangle$, normalized to have a double zero at $-\mu$ and a simple $1$-point at $\mu$, where $0<\mu<1$. These are its only marks. Section~\ref{candidate} recalls the construction, which defines $\mu$ independently of $A_2$. In particular $A_2\le\mu$.

\subsection{Main result}
Remove the closed disk with diameter $[0,1]$ from the strip $0<\real z<2$ and denote the remaining domain by
\[
 Q=\{x+iy:0<x<2,\ x^2+y^2>x\}.
\]
Let $U$ be the bounded harmonic function on $Q$ with continuous boundary values $0$ on the imaginary axis and $1$ on the circle and the line $\real z=2$. No values are prescribed at $0$ or $\infty$. Thus $U$ is the harmonic measure of the two boundary pieces interchanged by $z\mapsto2/z$.

\begin{theorem}\label{main}
The minimum of $\rho$ on $F_2$ is
\begin{equation}\label{value}
 A_2=\mu=\tan\!\left(\frac{\pi}{4}\bigl(1-U(\sqrt2)\bigr)\right).
\end{equation}
A function $f\in F_2$ attains this minimum if and only if, for some $|u|=1$,
\[
 f(z)=h(uz)\quad\text{or}\quad f(z)=1-h(uz)\qquad(z\in\D).
\]
\end{theorem}

Numerically, $A_2\approx0.02529002677$. For the numerical size of $\mu$ we use only the rigorous bound $\mu<0.0253$ of Lemma~\ref{upper}. Theorem~\ref{main}, Corollaries~\ref{cor:free}--\ref{cor:chocolate} and Proposition~\ref{prop:prescribed} have been formally verified in Lean~4 \cite{Lean,Mathlib}. The source files for all five proofs are available in version~1.1.0 of the Lean formalization~\cite{Code} (\href{https://github.com/Jxxxx-2001/goldberg-constants-lean/tree/f7a45fdb9a9e1a1a993394772c34d6d3b84702ff}{\textcolor{blue}{GitHub commit~\texttt{f7a45fd}}}). The repository includes instructions for building the project and checking each proof and its dependencies.

\subsection{Outline of the proof}
There are two obstacles. First, a competitor may have many marks. On an outer annulus the monodromy leaves only three possible pairs of counts, up to interchange. Factoring out the zeros of $f$ and of $1-f$ gives two ways of counting the zeros of the same derivative. The counts disagree in two of the three cases. Second, the two remaining zeros need not coincide. If they are distinct, a critical point supplies a variation of their positions. At a minimum all such variations must obey a common balance condition. Section~\ref{finish} shows that the critical point cannot satisfy this condition. The reader may start there after reading Lemma~\ref{count} and Lemma~\ref{variation}.

\section{Four related extremal problems}\label{problems}
In the first two questions of \cite{Questions} the center may vary. For a finite nonempty set $P\subset\D$ put
\[
 \Delta(z,w)=\left|\frac{z-w}{1-\bar w z}\right|,
 \qquad r(P)=\min_{w\in\D}\max_{z\in P}\Delta(z,w).
\]
The minimum exists since the maximum tends to $1$ at the unit circle. For curvature $-1$ the least hyperbolic radius is $2\operatorname{artanh}r(P)$. Moving a minimizing center to zero identifies $r(P)$ with the Euclidean radius of the recentered marks.

\subsection{One zero and two one-points}
\begin{corollary}\label{cor:free}
For functions with one simple zero and two $1$-points counted with multiplicity, the least hyperbolic radius is $2\operatorname{artanh}\mu$. The extremals are precisely $1-h\circ\varphi$, where $\varphi$ ranges over the automorphisms of $\D$.
\end{corollary}
\begin{proof}
Let $P_f$ be the set of distinct marks. Precomposition by a disk automorphism preserves multiplicities. Since $|\varphi_w(z)|=\Delta(z,w)$ for the change of center below, we have
\[
 r(P_f)=\min_{w\in\D}\rho(f\circ\varphi_w^{-1})\ge A_2,
 \qquad \varphi_w(z)=\frac{z-w}{1-\bar w z}.
\]
If equality holds, choose a minimizing $w$. The multiplicities force $(f\circ\varphi_w^{-1})(z)=1-h(uz)$ in Theorem~\ref{main}. Conversely, if $f=1-h\circ\varphi$, moving $\varphi^{-1}(0)$ to zero leaves only a rotation in the argument of $h$. The resulting radius is $\mu$, so the lower bound is attained.
\end{proof}
In particular the two $1$-points coalesce. Off its two marks each extremal covers $\Om$, so its inverse has no singular value outside $\{0,1,\infty\}$. This is the covering property in the Belyi-type question of \cite{Questions}, stated here for a disk source.

\subsection{Real symmetry}
\begin{corollary}\label{cor:real}
The same minimum holds under $f(\bar z)=\ol{f(z)}$. With the center at zero the only extremals are $1-h(z)$ and $1-h(-z)$.
\end{corollary}
\begin{proof}
For a conjugation-invariant set, a center and its conjugate give the same radius. The hyperbolic disks of that radius about the marks are geodesically convex. Their intersection contains both centers and hence their midpoint. This real center can be moved to zero by a real automorphism. The covering $h$ is real by reflection (Section~\ref{candidate}). In $1-h(uz)$ the unique zero $\mu/u$ must be real, forcing $u=\pm1$.
\end{proof}

\subsection{The Belgian chocolate problem}
The third problem prescribes a simple zero at $0$ and simple $1$-points at $\pm it$, with no other marks, and retains real symmetry. By \cite[Theorem~2.1]{BC} the feasible parameters form $[t_*,1)$, where $t_*=\tan(\pi d_*/4)$ and $d_*$ is the harmonic measure of the lower semicircle in the balanced slit domain of that paper.
\begin{corollary}\label{cor:chocolate}
The Belgian chocolate disk constant satisfies $t_*>A_2$.
\end{corollary}
\begin{proof}
At the left endpoint there is a real-symmetric interpolant $f_*$ whose only marks are $0$ and $\pm it_*$. Thus $A_2\le\rho(f_*)=t_*$. Equality would force the two $1$-points to coalesce by Theorem~\ref{main}, whereas $it_*\ne-it_*$ since $t_*>0$.
\end{proof}

In the control formulation, let $\delta_*$ be the supremum of the positive parameters for which a finite-order stabilizing controller exists. By \cite[Theorems~1.1 and~2.1]{BC} and Corollary~\ref{cor:chocolate}, the strict decrease of $t\mapsto(1-t^2)/(1+t^2)$ on $(0,1)$ gives
\[
 \delta_*=\frac{1-t_*^2}{1+t_*^2}
 <\frac{1-A_2^2}{1+A_2^2}
 =\frac{1-\mu^2}{1+\mu^2}.
\]

\subsection{Rational functions of prescribed degree}\label{sec:prescribed}
Eremenko's fourth question \cite{Questions} restricts the preceding three problems to rational functions of prescribed degree. Write $f=P/Q$ in lowest terms and set $\deg f=\max(\deg P,\deg Q)$. Poles on the unit circle are allowed. Let $J(f)=r(P_f)$ in the first two problems and $J(f)=t$ in the third. Denote the respective infima for $\deg f=n$ by $G_n,G_n^{\R},T_n$.

\begin{proposition}[Prescribed degree]\label{prop:prescribed}
For every integer $n\ge2$, the three normalized constants $G_n,G_n^{\R},T_n$ are effectively computable real algebraic numbers. In each class,
\[
 \inf_{\deg f=n}J(f)=\min_{\deg f\le n}J(f).
\]
A uniform finite algorithm determines this value, decides attainment at degree exactly $n$ and gives a semialgebraic description of all extremal representatives under either degree condition.
\end{proposition}
\begin{proof}
All three classes contain $-2z(1+z)/(1-z)^2$ under the degree bound. Its only disk zero is simple at zero and its $1$-points are $\pm i/\sqrt3$.

In the first two problems move a minimizing center of each competitor to zero, using a real automorphism in the symmetric case. This preserves degree. For a minimizing sequence under the degree bound in any of the three problems, all marks now lie in some $|z|\le R<1$. The compactness argument of Section~\ref{sec:compactness}, with the counts interchanged and $R$ in place of $r_*$, gives a locally uniform limit with the required fibres. Normalize the joint coefficient vectors of $(P_j,Q_j)$ to norm one and take a convergent subsequence. The limiting identity $fQ=P$ rules out $Q\equiv0$. Cancellation gives degree at most $n$, so the minimum is attained.

If a minimizer centered as above, written as $P/Q$, has degree $k<n$, then $k\ge2$. For $\lambda<1$ sufficiently close to one, $f(\lambda z)$ has its marks $a,b,c$ in $\D$, listed with multiplicity, and no marks or poles on the unit circle. Replace its numerator by
\[
 P(\lambda z)+\eps z^{n-3}(z-a)(z-b)(z-c).
\]
For sufficiently small nonzero real $\eps$ outside a finite exceptional set the pair is coprime of degree $n$. The perturbation preserves the marks and, by Rouch\'e's theorem on the unit circle applied to the numerator and its difference with the denominator, introduces no others. In the real classes take $Q(0)=1$ before dilation. Uniqueness of the reduced normalized pair and conjugation invariance of the marks give real coefficients throughout. The new objective is at most $J(f)/\lambda$, the largest modulus of the dilated marks. Letting $\lambda\uparrow1$ proves the equality.

Normalize $Q(0)=1$ and require $0<s<1$ and $a,b,c\in\D$. Coprimality, degree, symmetry and the complete disk fibres are real polynomial conditions with quantifiers. Indeed, write $P=(z-a)A$ and $P-Q=(z-b)(z-c)B$ with $A,B,Q$ zero-free in $\D$. For the first two problems test $r(P_f)\le s$ by a common center $u\in\D$ satisfying $|z-u|^2\le s^2|1-\bar u z|^2$ at all three marks. For the third require $(a,b,c)=(0,is,-is)$. Effective real quantifier elimination and root isolation \cite{BPR} determine the lower endpoint. At that endpoint a successful covering test forces equality. Testing the exact degree decides attainment. Retaining the marks and factor parameters gives a quantifier-free description from which polynomial multiplication recovers all normalized extremal pairs. Different orderings of factors may yield the same pair.
\end{proof}

\section{The canonical covering and harmonic measure}\label{candidate}
\subsection{Two ways to double a quadrilateral}
We use the modular description of \cite[Sections~6--7]{BE}. The right half of a fundamental region for $\langle A^2,B\rangle$ is
\[
 D^+=\{w\in\HH:0<\real w<2,\ |w-1/2|>1/2\}.
\]
Indeed, reflect across the imaginary axis. The vertical sides of the resulting region are paired by $A^2$ and the semicircles by $B$. The four open half-planes beyond the sides are disjoint. Each pairing sends the complement of one exterior half-plane into the closure of its partner, so a nonempty reduced word sends an interior point outside the region. Conversely, translate a point into the strip and apply $B$ or $B^{-1}$ if it lies inside a forbidden semicircle. Each such step increases the height. Only finitely many orbit points in the strip lie above a given positive height, by $\im(\gamma w)=\im w/|cw+d|^2$ for integral bottom row $(c,d)$ and discreteness of translations. This proves the assertion.

Choose $\phi:\HH\to D^+$ conformal, taking $\infty,-b_0,-1,1$ to $\infty,0,1,2$ in order, where $b_0>1$ is determined by boundary correspondence \cite{Pom}. Identify the left half of the fundamental region with a second copy of $D^+$ by reflection $w\mapsto-\bar w$. On the right vertical side $A^{-2}w=w-4=-\bar w$, and on the right semicircle $Bw=w/(1-2w)=-\bar w$. Thus the two copies are glued pointwise along these sides and the imaginary axis. Only $[1,2]$ remains free.

Use $\phi^{-1}$ on the first copy and its complex conjugate on the second. Schwarz reflection across the open sides joins these charts to give the sphere slit along $[-1,1]$, with the two cusps $\infty,-b_0$ omitted. The inverse branch of $z\mapsto(z+1/z)/2$ taking values in $\D$ puts the punctures at $0,-c_0$, where
\[
 c_0=b_0-\sqrt{b_0^2-1}=\frac{2\mu}{1+\mu^2},\qquad 0<\mu<1.
\]
The coordinate $-(z+\mu)/(1+\mu z)$ moves them to $-\mu,\mu$. To see how $\lambda$ extends, note that the stabilizer of $\infty$ in $\Gamma(2)$ is $\langle A\rangle$. In $\langle A^2,B\rangle$ the $A$-exponent sum is even, so the stabilizer reduces to $\langle A^2\rangle$. At $0$ the full stabilizer $\langle B\rangle$ remains. Local coordinates are therefore $e^{i\pi w/2}$ and $e^{-i\pi/w}$, respectively. Since $\lambda(w)\sim16e^{i\pi w}$ at $\infty$ and $1-\lambda(w)=\lambda(-1/w)$, filling the punctures gives a double zero and a simple $1$-point. There are no other marks since the covering takes values in $\Om$.

Reflection descends to conjugation in the disk coordinate, so $\lambda(-\bar w)=\ol{\lambda(w)}$ gives $h(\bar z)=\ol{h(z)}$. Any two coverings corresponding to this subgroup are equivalent. The equivalence and its inverse extend across the punctures by removability. The resulting disk automorphism preserves the pseudohyperbolic distance $2\mu/(1+\mu^2)$, strictly increasing for $0<\mu<1$. It thus preserves $\mu$ and fixes both normalized marks, so it is the identity.

\subsection{The harmonic measure formula}
For the second doubling, $\phi$ maps $(-1,1)$ onto the real interval $(1,2)$. Schwarz reflection across $(-1,1)$ extends $\phi$ to a conformal map from the plane cut along the two complementary real rays onto $Q$. The transformation
\[
 s=\sqrt{(1+z)/(1-z)},\quad \real s>0,\qquad \zeta=(s-1)/(s+1)
\]
takes this cut plane onto $\D$. The two banks over $\infty$ and $-b_0$ give the four prime ends $i,\eta,\bar\eta,-i$ in cyclic order, with $\eta=(-1+i\sqrt{b_0^2-1})/b_0$. The arc through $-1$ corresponds to the circle and that through $1$ to the right wall. The Poisson integral of the indicator of their union gives $U$ in disk coordinates. For uniqueness, the difference of two bounded solutions tends to zero except at the four ends. By the maximum principle its absolute value is bounded by $\eps\sum_\xi\log(2/|\zeta-\xi|)$, summed over those ends, for every $\eps>0$. Let $\eps$ decrease to zero.

Apply the automorphism $T_t(\zeta)=(\zeta-t)/(1-t\zeta)$. The sum of the real parts of $T_t(i)$ and $T_t(\eta)$ tends to $2$ as $t\downarrow-1$ and is negative at $t=0$. At a zero of this sum the four images are $w,-\bar w,-w,\bar w$ in order, with $w$ in the first quadrant. Taking the absolute value of the cross ratio gives
\[
 (\real w)^2=\frac{|i-\eta|^2}{|i-\bar\eta|^2}
 =\frac{b_0-\sqrt{b_0^2-1}}{b_0+\sqrt{b_0^2-1}}=c_0^2 .
\]
The involution $z\mapsto2/z$ interchanges $0$ and $\infty$ and reverses the sign of the imaginary part. It therefore exchanges opposite prime ends and agrees with the half turn on all four images. Hence it is the half turn in this coordinate, and $\sqrt2$ maps to zero. Each of the two arcs now has length $2\arccos c_0$. Taking the Poisson mean at zero and using $c_0=\sin(2\arctan\mu)$ gives
\[
 U(\sqrt2)=\frac{2}{\pi}\arccos c_0,\qquad
 \mu=\tan\left(\frac{\pi}{4}(1-U(\sqrt2))\right).
\]

\subsection{Numerical evaluation and a rigorous upper bound}
For a bounded continuous function $g$ on the right edge of the strip put
\[
 P_g(x+iy)=\int_{\R}\frac{g(t)\sin(\pi x/2)}
 {4(\cosh(\pi(y-t)/2)+\cos(\pi x/2))}\dd t .
\]
This is the strip Poisson integral with left boundary value zero. Starting at $g_0=1$, iterate $g_{k+1}(y)=1-P_{g_k}(2/(2+iy))$. Since $P_1(z)=\real z/2$, this is a contraction with factor at most $1/2$. At its fixed point $g$, the sum $P_g(z)+P_g(2/z)$ has the prescribed boundary values, so $U(\sqrt2)=2P_g(\sqrt2)$. After 60 iterations, Gauss--Legendre quadrature on $[-28,28]$ with either 1024 or 1536 nodes gives
\[
 U(\sqrt2)\approx0.96780660014,\qquad \mu\approx0.02529002677 .
\]
The latter differs slightly from the approximation $0.0252896$ in \cite[Theorem~1.4]{BE}. The following bound is independent of the quadrature.

\begin{lemma}\label{upper}
$0<\mu<0.0253$.
\end{lemma}
\begin{proof}
All terminating decimals in inequalities are rational numbers.
Take $p_j=7/2,4,10$ and 
\[
 (b,c_1,c_2,c_3)=10^{-6}(481264,81947,-832127,-1774270).
\]
 The bounded harmonic function
\[
 V(z)=\real(H(z)+H(2/z)),\quad
 H(z)=bz+\sum_j c_j\big((p_j-z)^{-1}-(p_j+z)^{-1}\big)
\]
vanishes on the imaginary axis and is invariant under the involution. On $z=2+iy$ put $X=y^2$, $D_k=k/(X+k^2)$. Then
\begin{align*}
 1-V(z)&=1-2b-\frac{4b}{X+4}\\
 &\quad-\sum_j c_j\left[D_{p_j-2}-D_{p_j+2}
 +\frac{2}{p_j^2}(D_{2-2/p_j}+D_{2+2/p_j})\right].
\end{align*}
Clearing the thirteen positive denominators gives a polynomial $P$. All fourteen coefficients of each of $(1+x)^{13}P(4x/(1+x))$ and $P(4+x)$ are positive. Their respective minima are $1099965706391376/187578125$ and $1171/31250$. This proves the boundary comparison. At the two exceptional ends add to $U$ the barrier $\eps\sum_{\pm}\log(2/|\zeta\pm1|)$ with $\zeta=(z-\sqrt2)/(z+\sqrt2)$, then let $\eps\downarrow0$. Hence
\[
 U(\sqrt2)\ge\sqrt2\left(2b+\sum_j\frac{4c_j}{p_j^2-2}\right).
\]
Replacing $\sqrt2$ by $1.414213562$ lowers the positive right side to a number $v$ satisfying $3.1416(1-v)/4<x-x^3/3$ for $x=0.0253$.
Now $\pi<3.1416$ and $\arctan x>x-x^3/3$ give the claim.
\end{proof}

\section{Monodromy on the outer annulus}\label{outer}
For the rest of the proof write $r=\rho(f)$, $m=N_0(f)$ and $n=N_1(f)$. By the preceding upper bound it suffices to consider
\[
 m>n>0,\qquad r\le r_*:=0.0255.
\]
Here we interchange $0$ and $1$ if necessary. We recall the short-word argument of \cite{BE} to keep track of the orientation of each covering.

\subsection{The cyclic covering}
On $r_*<|z|<1$ the map takes values in $\Om$. A positively oriented circle here gives a conjugacy class $W$ in the free group on $A,B$. Its exponent sums are $(m,n)$ by the argument principle. The signs follow from $\lambda(\tau)\sim16e^{i\pi\tau}$ and $\lambda(-1/\tau)=1-\lambda(\tau)$. The covering group is torsion-free and its parabolics are peripheral. Their sums are $(k,0),(0,k)$ or $(k,k)$, so $W$ is hyperbolic.

For $K=|\tr W|/2$, put $\alpha=\ac K$ and $J=\exp(-\pi^2/\alpha)$. Conjugate $W$ to $u\mapsto e^{2\alpha}u$. The coordinate $u=\exp(-i\alpha\log w/\pi)$ on the logarithmic strip gives the cyclic covering $J<|w|<1$ for the subgroup generated by $W$ itself. The positive generator goes to $W$ because increasing $\log w$ by $2\pi i$ multiplies $u$ by $e^{2\alpha}$. Even if $W$ is a proper power, the image of the fundamental group of the source annulus is precisely $\langle W\rangle$ for compatible base points. As the covering induces an injection on fundamental groups, the lift $G$ induces multiplication by $+1$ on the fundamental group. Thus $G/z$ has winding zero and $G=z e^L$ with $L$ single-valued and holomorphic.
With $L_0$ its constant Laurent coefficient, the mean of $\log|G|$ on $|z|=t$ is $\log t+\real L_0$. Letting $t$ tend to the two ends gives $\log J\le\log r_*+\real L_0$ and $\real L_0\le0$. Thus $J\le r_*$. Since $W\equiv I\bmod 2$ and $\det W=1$, the trace is $2\bmod 4$. At $K=9$ already $J>0.03276$ and $J$ increases with $K$. Hence $|\tr W|\le14$.

\subsection{The possible words}
\begin{lemma}\label{words}
If $m>n>0$ and $|\tr W|\le14$, a cyclically reduced representative of $W$ is, up to cyclic permutation, one of
\[
 A^2B,\quad A^3B,\quad A^2BAB,\quad A^4B,\quad A^2BABAB .
\]
\end{lemma}
\begin{proof}
Write a cyclically reduced representative as alternating nonzero powers of $A,B$, starting with $A$, with exponents $e_1,\ldots,e_k$ and $k$ even. Projectively this is a product of $A^{e_i}S$, $S(z)=-1/z$. In the basis $(1,1),(1,-1)$, $A^e S$ has matrix $\left(\begin{smallmatrix}e&e+1\\e-1&e\end{smallmatrix}\right)$. Multiplying each such matrix by the sign of its exponent gives $U_i+(|e_i|-1)\mathbf J$, where $\mathbf J$ is all ones and $U_i$ is $A$ for positive signs and $A^{\mathsf T}$ otherwise. Write $d_0=\sum_i(|e_i|-1)$. The trace of this nonnegative product is $|\tr W|$. Its constant term is at least two, and at least $2+4j(k-j)$ for $j$ positive signs by taking opposite off-diagonal entries. Linear terms contribute at least $2kd_0$, since the sum of entries of a product of $k-1$ such shears starts at two and increases by at least two per shear. All other terms are nonnegative.

For $k=2$, $e_1>e_2>0$ and $4e_1e_2-2\le14$, giving $(2,1),(3,1),(4,1)$. For $k\ge4$ mixed signs give $2+4(k-1)+2kd_0\le14$. Thus $k=4$ and $d_0=0$, when each exponent sum lies in $\{-2,0,2\}$. They cannot be distinct and positive. Equal signs must be positive, and $d_0\ge1$ since otherwise the sums coincide. Now $kd_0\le6$, so $k=4$ or $6$ and $d_0=1$. The doubled letter must be $A$ since $m>n$.
\end{proof}

\subsection{Eliminating the two words of absolute trace fourteen}
The outer annulus ignores the angular gaps between marks. We recover part of this lost modulus by allowing the inner boundary to follow radial slits.

\begin{lemma}\label{star}
Remove from $\D$ the closed segments from zero to radius $r$ in $q\ge1$ distinct directions. Suppose $\ell=\log(1/r)>\pi$. If the resulting ring is conformally equivalent to $a_0<|z|<1$, then
\[
 \log(1/a_0)\ge\ell+\frac{3\pi}{16q}.
\]
\end{lemma}
\begin{proof}
Both complementary components in the sphere are nondegenerate continua, so $0<a_0<1$. Use cylinder coordinates $x=\log(|z|/r)$ and $y=\arg z$. Lift each angular gap to an interval with midpoint $y_j$ and half-width $a_j$, so $\sum_j a_j=\pi$. For $q=1$ this is a single interval of length $2\pi$. Define $W_j$ on its gap and extend it by zero elsewhere. Our trial potential is given by
\[
 W_j=(1-|x|/a_j)_+(1-|y-y_j|/a_j)_+,
 \qquad u_0=\min(1,1-x/\ell),\qquad
 u=u_0-\sum_j\frac{3a_j}{8\ell}W_j .
\]
Since $a_j\le\pi<\ell$, $u$ vanishes on the outer circle. It equals one on the slits and near the origin. Each squared partial derivative of $W_j$ integrates to $(2/a_j)(2a_j/3)=4/3$. Since $\partial_xu_0=-1/\ell$ for $x>0$ and zero for $x<0$, we obtain
\[
 \int|\nabla W_j|^2=\frac83,\qquad
 \int\nabla u_0\cdot\nabla W_j=\frac1\ell\int W_j(0,y)\dd y=\frac{a_j}{\ell}.
\]
To compare energies without assuming boundary regularity of the conformal map, truncate $u$ to $[\eps,1-\eps]$ and rescale to $[0,1]$. The resulting function is constant near each boundary component and its energy is at most $(1-2\eps)^{-2}$ times that of $u$. Transport it to the standard annulus. The transported function $v$ is one near one end of the annulus and zero near the other. On almost every radius, Cauchy--Schwarz gives
\[
 1\le\left(\int_{a_0}^1|\partial_s v|^2s\dd s\right)
        \left(\int_{a_0}^1\frac{\dd s}{s}\right).
\]
Integrate in angle, use conformal invariance of Dirichlet energy and let $\eps\downarrow0$. Since the supports of the $W_j$ have disjoint interiors,

\[
 \frac{2\pi}{\log(1/a_0)}\le\int|\nabla u|^2
 =\frac{2\pi}{\ell}-\frac{3\sum a_j^2}{8\ell^2}.
\]
Use $\sum_j a_j^2\ge\pi^2/q$ and invert the inequality. The result follows from $(1-x)^{-1}\ge1+x$ with $x=3\pi/(16q\ell)$.
\end{proof}

For the last two words of Lemma~\ref{words}, $K=7$ and $m+n\le7$. Take the directions of the nonzero marks, so $1\le q\le7$. The star contains every mark, and a circle surrounding it still represents $W$. Choose the annulus coordinate preserving the ends. Applying the cyclic lift and the circular means argument to this ring gives $a_0\ge J$. Lemma~\ref{star} now implies
\[
 r\ge a_0\exp(3\pi/(16q))\ge J\exp(3\pi/112)>0.0255,
\]
contrary to our assumption.
We are left with $(2,1),(3,1),(3,2)$, in the order of the first three words.

\section{Derivative estimates and critical points}\label{lift}
\subsection{Two counts of the same critical set}
We first explain what the estimates must accomplish. Given $F=f$ or $1-f$, write $F=P_b e^g$, where $P_b$ is the monic polynomial formed from its $b$ zeros with multiplicity. The logarithm $g$ exists since $F/P_b$ is zero-free on $\D$. Set $R=0.026$.

\begin{lemma}\label{estimate}
Assume $r\le r_*$ and $m>n$. On $|z|\le R$ the following bounds hold for $|g'|$. For $(2,1)$ the bound for $f$ is $34$. For $(3,1)$ both bounds are $19$. For $(3,2)$ the bounds for $f$ and $1-f$ are $33$ and $36$, respectively. All bounds are strict.
\end{lemma}

\begin{lemma}\label{count}
Under these hypotheses $(m,n)=(2,1)$. If the zeros $a,b$ are distinct, there is exactly one critical point $c$ in $|z|<R$. It is simple, differs from all marks, lies in $|z|<r$, and satisfies
\begin{equation}\label{critical}
 |2c-a-b|<34|(c-a)(c-b)|.
\end{equation}
\end{lemma}
\begin{proof}
Apply the following argument only to the functions covered by Lemma~\ref{estimate}, thus only to $f$ in the case $(2,1)$. Write $M_b$ for the corresponding bound. For $r\le|z|\le R$ and $F(z)\ne0$,
\[
 \real\frac{zF'}F=\sum_{P_b(a)=0}\real\frac{z}{z-a}
       +\real(zg')\ge b/2-RM_b>0 ,
\]
since $2\real(1-u)^{-1}-1=(1-|u|^2)/|1-u|^2$ for $u\ne1$. The quotient on $|z|=R$ lies in the right half-plane. Writing $N_R$ for the number of zeros in $|z|<R$ counted with multiplicity, the argument principle gives
\[
 0=\operatorname{wind}_{|z|=R}(zF'/F,0)=1+N_R(F')-b .
\]
For $(3,1)$ this gives counts $2$ and $0$ for $f'$ and $-f'$, and for $(3,2)$ it gives $2$ and $1$. Both are impossible. For $(2,1)$ we get a single simple critical point $c$. If the zeros are distinct, all three marks are simple. Hence $c$ is unmarked and the positivity just proved forces $|c|<r$. Evaluating $f'/f$ at $c$ yields $2c-a-b=-(c-a)(c-b)g'(c)$, proving \eqref{critical}.

\end{proof}

The remainder of this section proves Lemma~\ref{estimate}. The key is to bound the positive powers of a logarithm on the outer annulus. The polynomial $P_b$ then disappears without requiring us to know its roots.

\subsection{Positive powers on the annulus}
For $p=2,3$ take $K=2p-1$, $d=\sqrt{p(p-1)}$ and define
\[
 x=\log w,\quad u=e^{-i\alpha x/\pi},\qquad
 \tau=p+d\frac{u-1}{u+1},\qquad H_p(w)=\lambda(\tau).
\]
The change $x\mapsto x+2\pi i$ acts on $\tau$ by $-A^p B$. For $(3,2)$ use $1/H_3(J/w)$. Indeed with $C=\left(\begin{smallmatrix}1&0\\-1&1\end{smallmatrix}\right)$ the modular transformations give $\lambda(C\tau)=1/\lambda(\tau)$, and $C(-A^3B)^{-1}C^{-1}=A^{-1}[A(AB)^2]A$. This fixes the orientation. In particular the two winding numbers for the reversed covering are $3$ and $3-1=2$. Choose the corresponding lift $G$ so that $f$ is this covering composed with $G$. Put
\[
 Y=\log H_p-px,\qquad Z=\log(1-H_p)-x .
\]
The winding numbers make these functions single-valued up to additive constants. For the direct coverings use $\Phi=Y$ for $f$ and $\Phi=Z$ for $1-f$. For the reversed one use $-Y(J/w),(Z-Y)(J/w)$, respectively. Thus $F=C_1 G^b\exp(\Phi(G))$ for a nonzero constant $C_1$ (the reversal contributes powers of $J$). Write $a_\nu$ for the zeros of $F$, repeated according to multiplicity. Comparing logarithms of $F/z^b$ on the outer annulus gives
\[
 g+\log(P_b/z^b)=bL+\Phi(G)+C',\qquad
 \log(P_b/z^b)=-\sum_{k\ge1}\frac{\sum_{\nu=1}^b a_\nu^k}{kz^k}.
\]
The series converges for $|z|>r$ and contains only negative powers. Since $g$ is holomorphic on $\D$, projecting and differentiating yields
\begin{equation}\label{positive}
 g'=\big([bL+\Phi(G)]_+\big)' ,
\end{equation}
where the projection retains strictly positive powers. Additive constants disappear. The positive series is evaluated inside by analytic continuation.

Write $B_0=\log(r_*/J)$ and $\xi=-\real L_0$, where $L_j$ denote Laurent coefficients. Circular means give $0\le\xi\le B_0$. For fixed $j>0$, the modulus of a Fourier coefficient of a nonnegative function is bounded by its mean. Apply this to $-\log|G|$ near the outer end and to $\log(|G|/J)$ near the inner end. Taking limits of the individual coefficients yields
\[
 |L_j+\bar L_{-j}|\le2\xi,\qquad
 |r_*^j L_j+r_*^{-j}\bar L_{-j}|\le2(B_0-\xi).
\]
Solving gives $|L_j|\le P$, $|L_{-j}|\le S r_*^j$ whenever
\[
 P\ge\frac{2(\xi+r_*(B_0-\xi))}{1-r_*^2},\qquad
 S\ge\frac{2(B_0-\xi+r_*\xi)}{1-r_*^2}.
\]
No continuous boundary values are assumed.

\subsection{A finite bound for the projection}\label{projection}
Put $u_0=0.7$. For $j>0$ let $A_j$ bound the modulus of the coefficient of $w^j$ in $\Phi$, and $A_{-j}$ that of $w^{-j}$ divided by $J^j$. We give bounds for $j=1,2$ below and use $C_0/(ju_0^j)$ thereafter. For $2R<t<1$ choose
\[
 E\ge\exp\left(\frac{Pt}{1-t}+\frac{Sr_*}{t-r_*}\right),\qquad
 u_+\ge t e^{-\xi},\qquad u_-\ge Je^\xi/t .
\]
We will have $z_\pm=u_\pm E/u_0<1$. In the norm $\sum|v_j|t^j$, both $G$ and $J/G$ then have norm below $u_0$, justifying absolute substitution. For $\delta=\pm1$, $j\ge1$, let $a_i,b_l$ be the respective coefficients of $s^i,s^l$ in
\[
 \exp\!\left(\frac{jPt s}{1-t s}\right),\qquad
 \exp\!\left(\frac{jS(r_*/t)s}{1-(r_*/t)s}\right)
\]
respectively. For $\exp(xys/(1-ys))$ the coefficient at $i>0$ is $y^i\sum_{k=1}^i\binom{i-1}{k-1}x^k/k!$, with constant one. Set $w_k=k(R/t)^{k-1}$ for $k>0$, zero otherwise. Then $0\le w_k\le1$. The derivative on the small disk due to the signed $j$th term is bounded by
\begin{equation}\label{loss}
 \frac{A_{\delta j}u_\delta^j}{t}
 \left[E^j-\sum_{i,l=0}^{D}a_i b_l(1-w_{\delta j+i-l})\right].
\end{equation}
Indeed, exponentiating the positive and negative parts of $\delta j(L-L_0)$ gives coefficientwise absolute majorants $a_i,b_l$ in the weighted norm. A pair contributes at degree $\delta j+i-l$, so even a negative initial degree is counted whenever the product has positive degree. After projection and differentiation the multiplier is bounded by $w_{\delta j+i-l}/t$. Since $\sum_{i,l\ge0}a_i b_l\le E^j$, writing $w_k=1-(1-w_k)$ gives
\[
 \sum_{i,l\ge0}a_i b_l w_{\delta j+i-l}
 \le E^j-\sum_{i,l=0}^D a_i b_l(1-w_{\delta j+i-l}).
\]
Only nonnegative terms of the loss outside the finite square were discarded. Multiplication by $A_{\delta j}u_\delta^j/t$ proves \eqref{loss}. The tail $j>N$ on each side contributes at most
\[
 \frac{C_0 z_\delta^{N+1}}{(N+1)t(1-z_\delta)} .
\]
Sum these two tails, \eqref{loss} for both signs up to $N$, and $bP/(1-R)^2$ from $bL$. This also gives uniform convergence of the projected derivatives. For $p=2,3$ the tuples $(t,C_0,N,D)$ are $(0.17,59,5,6)$ and $(0.14,66,3,4)$ respectively.

\subsection{Three evaluations of modular derivatives}\label{nodes}
For each of the functions $F=D_1,D_2,D_3$ below, put $\sigma=\sqrt J$ and define
\[
 c_n=\frac{1}{2\pi}\int_{-\pi}^{\pi} F(\sigma e^{i\theta})e^{-in\theta}\dd\theta .
\]
Write $q=e^{i\pi\tau}$ and $T=2\alpha d u/(1+u)^2$. With classical theta constants of nome $q$,
\[
 D_1=\partial_x\log H_p=T\theta_4^4,\qquad
 D_2=\partial_x\log(1-H_p)=-T\theta_2^4,\qquad
 D_3=D_2-D_1=-T\theta_3^4 .
\]
These identities follow by logarithmic differentiation of the classical Jacobi products \cite{DLMF}
\[
 H_p=16q\prod_{l\ge1}(1+q^l)^{8(-1)^l},\qquad
 1-H_p=\prod_{l\ {\rm odd}}\left(\frac{1-q^l}{1+q^l}\right)^8 .
\]
Indeed $\partial_x\log q=T$. After division by $T$, the coefficients of $q^k$, $k>0$, in $D_1$ are $8(-1)^k\sum_{l\mid k,\,4\nmid l}l$ by expanding geometric series, while those in $D_2$ are $-16\sum_{l\mid k} l$ for odd $k$ and zero for even $k$. Use Jacobi's four-square theorem and $\theta_3^4=\theta_2^4+\theta_4^4$. The constants $c_0$ are $p,1,1-p$ by winding. Conjugation at opposite angles gives real $c_n$, since $\tau(-\theta)=2p-\ol{\tau(\theta)}$. A logarithm term $a w^j$ contributes $ja\sigma^j$ to $c_j$, while $a(J/w)^j$ contributes $-ja\sigma^j$ to $c_{-j}$, since $J=\sigma^2$. Thus the normalized coefficient has modulus $|c_n|/(|n|\sigma^{|n|})$ for $n\ne0$. Inversion $w\mapsto J/w$ exchanges the two frequencies.

\paragraph{Geometric tails.}
For $y=\im\tau$, all three theta moduli are bounded by $\theta_3(iy)$, by absolute values and for $\theta_2$ by Poisson inversion followed by $|\theta_4(i/y)|\le\theta_3(i/y)$. For $y\ge1$ use $(1+2e^{-\pi}/(1-e^{-3\pi}))^4<7/5$ and for $y<1$ use inversion. Thus $y|\theta_j|^4\le(7/5)\max(y,1/y)$. Put $\gamma_0=-\alpha\log u_0/\pi$. On the circles $u_0,J/u_0$ take $u=e^{v+i\gamma}$, $-\alpha\le v\le\alpha$, $\gamma=\gamma_0,\pi-\gamma_0$, respectively. Then
\[
 y=\frac{d\sin\gamma}{\cosh v+\cos\gamma},\qquad |T|=\alpha y/\sin\gamma .
\]
On the outer circle $y\le d\tan(\gamma_0/2)<1$. On the inner one bound the maximum by $y+1/y$ and integrate $y$ on the full real axis, obtaining $2d(\pi-\gamma_0)$ by $s=\tanh(v/2)$. The two mean absolute values are therefore bounded by
\[
 C_o=\frac75\frac{2d+\alpha\cos\gamma_0}{d\sin^2\gamma_0},\quad
 C_i=\frac75\left(\frac{\pi d}{\sin\gamma_0}
 +\frac{2d-\alpha\cos\gamma_0}{d\sin^2\gamma_0}\right).
\]
Here $\sinh\alpha=2d$. For $p=3$ both bounds are below 66. For $p=2$ only the inner bound is below 59, and we use the symmetry below. Cauchy's coefficient formula yields $|c_n|\le C_0 w_0^{|n|}$ with $w_0=\sigma/u_0$ for the required derivatives. Thus dividing by $|n|\sigma^{|n|}$ gives precisely the tail bounds of Section~\ref{projection}.

\paragraph{Low frequencies.}
For $p=2$ only $D_1$ is needed. Under $w\mapsto-J/w$ one may take $u\mapsto-e^\alpha/u$, giving $\tau\mapsto3-1/(\tau-3)$. The modular transformations give $H_2(-J/w)=1/H_2(w)$, whence $D_1(-J/w)=D_1(w)$ by logarithmic differentiation. On the middle circle this replaces $\theta$ by $\pi-\theta$. Comparing Fourier coefficients gives $c_{-n}=(-1)^n c_n$. At $w=i\sigma$, $\tau=3+i$ and $D_1=(1-i)\alpha d\,\theta_3(i)^4/2=(1-i)y_0$. Since $D_1=2+2\sum_{n\ge1}i^nc_n$ there,
\[
 |c_1|\le y_0/2+\frac{59w_0^3}{1-w_0^2},\qquad
 |c_2|\le |y_0-2|/2+\frac{59w_0^4}{1-w_0^2}.
\]
For $p=3$ put $\vartheta_j=2\pi j/5$ for $j=1,2$. For $F=D_i$ and $n=\pm1,\pm2$ set
\[
 v_n=c_0+\tfrac25\sum_{j=1}^2\real
 \big[F(\sigma e^{i\vartheta_j})(e^{-in\vartheta_j}-1)\big].
\]
Indeed, orthogonality of the fifth roots of unity gives the identity
\[
 \widehat F_5(n)=\frac15\sum_{k=0}^4 F(\sigma e^{2\pi i k/5})e^{-2\pi i nk/5}
 =\sum_{\ell\in\mathbb Z} c_{n+5\ell}.
\]
Conjugate pairing gives $v_n=c_0+\widehat F_5(n)-\widehat F_5(0)$, in which the sample at angle zero cancels. Retain the $\ell=0$ terms and bound both remaining sums by geometric series to obtain
\[
 |v_n-c_n|\le 66\frac{w_0^{5+n}+w_0^{5-n}+2w_0^5}{1-w_0^5}.
\]
The last term accounts for replacing the discrete mean by the true mean.

\subsection{Verification of the bounds}
For the two complex evaluations use $v=2j\alpha/5$, $\tau=3+d(\tanh v+i/\cosh v)$ and $T=\alpha d/(1+i\sinh v)$. Use $|q|<0.3$ and replace $\theta_3,\theta_4$ by $1+2(\pm q+q^4\pm q^9)$ with error bounded by $2(0.3)^{16}/(1-0.3^9)$ in each coordinate before taking fourth powers. For $y_0$ use $e^{-\pi}<1/20$ in this error formula.
We obtain $1.736559<y_0<1.736560$. The pairs $(D_1,D_3)$ at the two nodes, with error below $0.000003$ in each coordinate, are
\[
 (2.674762-2.959663i,-2.658700+2.652325i),\quad
 (2.012481-1.655592i,0.445900+1.168459i).
\]
In the order $+1,+2,-1,-2$ we can thus use $(15,19,15,19)$ for $p=2$. For $p=3$ we get $(7,29,21,34)$, $(10,28,6,20)$ and $(4,13,26,26)$ for $D_1,D_2,D_3$, respectively. For the reversed covering use the first and third tuples with their two halves exchanged.

For reproducibility, round interval endpoints outwards to multiples of $10^{-21}$ and use integer square roots. For $\pi$ use $16\arctan(1/5)-4\arctan(1/239)$ with 18 terms and the first omitted term. For sine, cosine and exponential on $[-9,9]$ use degree 72 with error at most $3^9 9^{73}/73!$. Exponentiating the endpoints verifies enclosures of width $10^{-12}$ for $\log u_0$ and $\ac K$ ($K=3,5,7,9$), with respective left endpoints
\[
 -0.356674943939,\quad 1.762747174039,\quad 2.292431669561,
 \quad 2.633915793849,\quad 2.887270950357 .
\]
These enclosures also verify the two trace cutoffs of Section~\ref{outer}. For $p=2,3$ they give $B_0\in[L_*,H_*]$ with intervals $[1.929,1.930]$ and $[0.636,0.637]$, respectively.

Partition $[0,1]$ at $0.08,0.32,0.75$ for $p=2$ and at $0.42$ for $p=3$. On each piece $l\le\xi/B_0\le h$, use
\[
 P=\frac{2H_*(h+r_*(1-h))}{1-r_*^2},\qquad
 S=\frac{2H_*(1-l+r_*l)}{1-r_*^2}.
\]
Round each up to a multiple of $10^{-4}$ before computing $E$. With $T_{12}(x)=\sum_{j=0}^{12}x^j/j!$, bound $e^x$ between $T_{12}(x)$ and $T_{12}(x)+2x^{13}/13!$ for $0\le x\le2$. Round up the latter bound for $E$ and the bounds $t/T_{12}(lL_*)$, $(r_*/t)/T_{12}((1-h)L_*)$ for $u_+,u_-$ in the same way.

For example, on the first piece for $p=2$ this gives 
\[
 (P,S,E,u_+,u_-)=(0.3997,3.8626,2.1458,0.1700,0.0255).
\]
 In all six pieces $u_\pm E<u_0$. Summing as in Section~\ref{projection} and rounding upwards to thousandths gives $33.056,32.058,25.722,32.913$ for $p=2$. For $p=3$ the componentwise maxima over both pieces are $18.185,18.025,31.597,35.145$, in the order $f,1-f$ for $(3,1)$ followed by $f,1-f$ for $(3,2)$. This proves Lemma~\ref{estimate}.

\section{Holomorphic variations preserving marked fibres}
The difficulty in moving the marks is that a small perturbation on compact sets can create extra preimages near the unit circle. We change the independent variable on the entire outer piece. The pole of its first variation is absorbed inside a small disk about a critical point.

\begin{lemma}\label{variation}
Suppose the full fibres of $0,1$ consist of three distinct simple marks $P=\{a,b,s\}$ and $f'(c)=0$ at $c\in\D\setminus P$. For arbitrary $\beta,\gamma\in\CC$ put
\[
 V(z)=\beta-\bar\beta z^2+\frac{\gamma}{z-c}
                  -\frac{\bar \gamma z^3}{1-\bar c z}.
\]
For all sufficiently small $t>0$ there is a holomorphic function $f_t$ on $\D$ with exactly three simple marks, one for each $p\in P$, of the same value as before and with
\[
 p(t)=p-tV(p)+O(t^2).
\]
\end{lemma}

\subsection{Splitting a boundary function}
Choose $\rho>0$ so a slightly larger closed disk about $c$ lies in $\D$, misses $P$ and contains no other critical point. Write $z=c+\rho\zeta$. On $|\zeta|=1$ use the real Banach space underlying the complex Wiener algebra $\mathcal W=\ell^1(\mathbb Z,\CC)$ with convolution and the sum norm. Completeness follows from that of $\ell^1$, submultiplicativity from absolute summation. Its elements give continuous boundary functions by uniform convergence. For $v=\sum v_j\zeta^j$ write $v_+$ for the part including the constant and $v_-$ for the negative part. Define
\[
 Hv=z^2\sum_{j\ge1}\bar v_{-j}
           \left(\frac{\rho z}{1-\bar c z}\right)^j,\qquad
 Iv=v_++Hv,\qquad Ov=-v_-+Hv .
\]
These are bounded real linear maps and $I-O=1$. Indeed, with $h_0=|c|+\rho<1$ the norm of the ratio is at most $\rho h_0/(1-|c|h_0)<1$ by the geometric series. On $|z|\le1$ its modulus is at most $\rho/(1-|c|)<1$. Thus $Iv$ extends to the closed inner disk, $Ov$ to the closed exterior piece in $\ol{\D}$, continuously and holomorphically in their interiors. Each extension has supremum norm at most $2\|v\|$. On $|z|=1$ one has $Hv=z^2\ol{v_-}$, so $\real(Ov/z)=0$.

\subsection{Matching the two holomorphic maps}
Put $B(z)=\beta-\bar\beta z^2$, $g(z)=\gamma f'(z)/(z-c)$ with the removable value filled in, and use two independent real parameters $t,e$. On the gluing circle set
\[
 \phi_i=(1-e)z+tB+Iv,\qquad \phi_o=(1-e)z+tB+Ov,
\]
\[
 \mathcal F(v,t,e)=\frac{f(\phi_i)+tg(\phi_i)-f(\phi_o)}{f'(z)}.
\]
Here division is by a fixed function. To check real analyticity choose $0<l<1<L$ with the closed collar $l\le|\zeta|\le L$ in the disk and free of zeros of $f'$. For $u=f,g$, Cauchy's estimate on disks of a common radius $\delta>0$ about this collar gives $\sup |u^{(k)}(z)/k!|\le M\delta^{-k}$ there. The Laurent integrals on the two rims bound the Wiener norm of each such coefficient by
\[
 M\delta^{-k}\left(\frac{1}{1-L^{-1}}+\frac{l}{1-l}\right).
\]
The same two-rim bound puts $1/f'$ in $\mathcal W$. Hence the series for $u(z+w)$ converges absolutely in $\mathcal W$ for $\|w\|<\delta$ and agrees pointwise with the claimed composition. Each homogeneous term is given by continuous multilinear multiplication. This proves the asserted analyticity over $\R$, including the conjugation in $H$.

At zero the map vanishes, with derivatives $D_v\mathcal F(0,0,0)[w]=Iw-Ow=w$, $\partial_t\mathcal F=\gamma/(z-c)$ and $\partial_e\mathcal F=0$. The real analytic implicit function theorem in Banach spaces gives
\[
 v=-t\gamma/(z-c)+O((|t|+|e|)^2).
\]
Set $M_0=2|\beta|+2(|\gamma|/\rho+1)$ and fix $K=1+M_0^2$. Now use $e=Kt^2$. For all sufficiently small $|t|$, $\|v\|\le(|\gamma|/\rho+1)|t|$. On the unit circle the perturbation $tB+Ov$ is tangent and has norm at most $M_0|t|$. Consequently for $t\ne0$
\[
 |\phi_o|^2\le (1-Kt^2)^2+M_0^2t^2<1 .
\]
On the gluing circle there is a fixed margin to the unit circle. The maximum principle puts the exterior image in the disk, and the inner image stays in the chosen enlarged disk. At $t=0$ use the identity on the open disk. Substitution into $O$ gives $\phi_o=z+tV+O(t^2)$ uniformly on the closed exterior piece. The reflection term has a minus sign since the coefficient of $\zeta^{-1}$ in the linear part of $v$ is $-t\gamma/\rho$.

\subsection{Control of the full fibres}
Take $f_t=f\circ\phi_o$ outside and $f_t=(f+tg)\circ\phi_i$ inside. The continuous traces agree by $\mathcal F=0$. Splitting triangles along the circle and passing to the limit from both sides cancels the common arcs, so Morera's theorem gives holomorphy on $\D$.

The inner piece avoids $\{0,1\}$ by compactness and uniform convergence. Outside, every mark must satisfy $\phi_o(z)=p$ for some $p\in P$. Take pairwise disjoint closed disks about the marks in the interior of the outer piece. Uniform closeness of $\phi_o$ to the identity up to the unit circle puts all solutions in their respective disks. On each boundary Rouch\'e's theorem gives exactly one simple solution. This argument requires no global univalence of $\phi_o$. Inserting the solution in the expansion of $\phi_o$ gives the asserted motion and proves Lemma~\ref{variation}.\hfill$\square$

\section{Proof of the main theorem}\label{finish}
By Section~\ref{candidate} and Lemma~\ref{count}, the infimum is unchanged if we minimize over functions with two zeros $a,b$ and one simple $1$-point $s$. We allow $a=b$. The proof now has two parts. The monodromy of a double zero determines the covering to which we can lift. If the zeros are distinct, we show that the motions of Lemma~\ref{variation} violate a necessary condition for minimality.

\subsection{The two-point case}
Suppose $a=b$ and $r\le r_*$. It is important to identify the image subgroup up to a \emph{single} conjugation. Local multiplicities alone specify only the conjugacy class of each peripheral loop. We give the argument under the trace bound of Section~\ref{outer}, so we do not need the general subordination assertion of \cite[Theorem~6.1 of the preprint]{BE}.

Choose positive geometric generators about $a,s$ whose product represents the outer loop. Since the local degrees are two and one, their images after a common conjugation are $A^2,VBV^{-1}$ for some $V\in\Gamma(2)$. Take a determinant-one representative of $V$ with odd lower right entry $d$. The lower left entry of $VBV^{-1}$ is $-2d^2$, so
\[
 \tr(A^2VBV^{-1})=\tr(VBV^{-1})+4(VBV^{-1})_{21}=2-8d^2 .
\]
By the absolute trace bound of 14 we have $|d|=1$. Choose the sign to make $d=1$ and put $j=V_{12}/2$, $k=-V_{21}/2$. These are integers. The determinant condition and commutation of $A^j$ with $A^2$ give
\[
 V=\begin{pmatrix}1-4jk&2j\\-2k&1\end{pmatrix}=A^jB^k,\qquad
 \langle A^2,VBV^{-1}\rangle=A^j\langle A^2,B\rangle A^{-j}.
\]
Thus, with the corresponding choice of base point in the fibre, the covering lifting criterion gives $f=h\circ\psi$ on $\D\setminus\{a,s\}$. Bounded removability and the maximum principle extend $\psi$ to a disk self-map. The identity extends by continuity, so the unique marks of $h$ give $\psi(a)=-\mu$ and $\psi(s)=\mu$. Schwarz--Pick gives
\[
 2\mu/(1+\mu^2)\le\Delta(a,s)\le 2r/(1+r^2).
\]
The second inequality follows from the hyperbolic triangle inequality. Thus $r\ge\mu$. Equality requires equally distant opposite points and a disk automorphism preserving their hyperbolic midpoint zero, hence a rotation.

\subsection{Attainment of the minimum}\label{sec:compactness}
Choose a minimizing sequence $f_j$ in the $(2,1)$ class. Since $h$ is admissible and $\mu<r_*$, discard finitely many terms so that every mark lies in $|z|\le r_*$. Pass to a subsequence along which the three marks converge. Montel's theorem gives a further subsequence converging spherically on compact subsets of $r_*<|z|<1$, where $0,1,\infty$ are omitted.

The limit cannot be identically infinite. Otherwise $|f_j|>1$ on a fixed circle in the annulus for large $j$, and Rouch\'e's theorem would give equal counts for $f_j$ and $f_j-1$. A pole is excluded by bounding $f_j$ on a small surrounding circle and applying the maximum principle. Thus convergence is ordinary and uniform on each concentric circle in the annulus. Apply the maximum principle to $f_j-f_k$ to extend the Cauchy property to its interior. We obtain a holomorphic limit on $\D$.

The limit takes the prescribed values at the limiting marks. It is nonconstant, and marks of different values cannot collide. Rouch\'e's theorem on disjoint small circles about the limiting positions preserves the multiplicities, adding them at a collision. A further preimage would give another preimage for $f_j$ by the same argument. The maximum of the three moduli is continuous, so the limiting function attains the infimum.

\subsection{Why two distinct zeros cannot minimize the radius}
Let $f$ be \emph{any} minimizer. Assume $a\ne b$ and take $c$ from Lemma~\ref{count}. Only the outermost marks
\[
 \mathcal E=\{p\in\{a,b,s\}: |p|=r\}
\]
can affect the first variation of $r$. For these marks Lemma~\ref{variation} gives
\[
 \frac{|p(t)|-r}{r}=-t\real\frac{V(p)}p+O(t^2).
\]
As $(\beta,\gamma)$ varies, the vectors of first-order coefficients form a real linear subspace of $\R^{\mathcal E}$. If a vector had all entries negative, small positive $t$ would move every outermost mark inward and the others would still have modulus less than $r$. Separation from the open negative orthant therefore gives weights $\lambda_p\ge0$ of sum one such that
\[
 \sum_{p\in\mathcal E}\lambda_p\real\frac{V(p)}p=0
 \qquad(\beta,\gamma\in\CC).
\]
The separating functional vanishes on the subspace and is nonpositive on the open negative orthant. Its coefficients are therefore nonnegative and can be normalized to sum to one. In particular the \emph{same} weights work for both parameters. Taking $\gamma=0$ uses $\real((\beta-\bar\beta p^2)/p)=(1-r^2)\real(\beta\bar p)/r^2$. Taking $\beta=0$ and varying the phase of $\gamma$ gives the second of the identities
\begin{equation}\label{balance}
 \sum_p\lambda_p p=0,\qquad
 \sum_p\frac{\lambda_p}{p(p-c)}
   =\sum_p\frac{\lambda_p\bar p^2}{1-\bar p c}.
\end{equation}
The first identity rules out a single positive weight. With two positive weights the points would be $p,-p$ with equal weights. The difference between the two sides of the second identity would then be
\[
 \frac{1-r^4}{(p^2-c^2)(1-\bar p^2c^2)}\ne0.
\]
Consequently $|a|=|b|=|s|=r$ and all three weights are positive.

Put $S=a+b+s$ and $P(z)=(z-a)(z-b)(z-s)$. Since $\sum\lambda_p/p=0$ by conjugating the first identity in \eqref{balance}, we have
\[
 \sum_p\frac{\lambda_p}{z-p}=\frac{z(z-S)}{P(z)},\qquad
 \sum_p\frac{\lambda_p}{p(p-z)}=-\frac{z-S}{P(z)}.
\]
Indeed the first numerator vanishes at zero and its other coefficients follow from the expansion $1/z+O(z^{-3})$ at infinity. Subtracting the value at zero and dividing by $-z$ gives the second identity, also at zero by continuity. Set $E=c-S$ and $B_c=|(c-a)(c-b)|>0$. At $z=c$, \eqref{balance} now implies
\begin{equation}\label{error}
 |E|\le B_c |c-s|\frac{r^2}{1-r^2}
       \le\frac{2r^3}{1-r^2} B_c .
\end{equation}

It remains to compare $c$ with the midpoint of the zeros. Equal moduli give
\[
 |(s+a)(s+b)|\le r|2s+a+b|.
\]
When the product is nonzero, this follows by taking the real part of $s/(s+a)+s/(s+b)$, which is one. Now
\[
 (c-a)(c-b)-(s+a)(s+b)=E(c+s),\qquad 2s+a+b=2c-a-b-2E .
\]
Using $|c+s|\le 2r$, then \eqref{critical} and \eqref{error}, gives
\[
 \begin{aligned}
 B_c&\le r|2c-a-b|+4r|E|\\
 &\le\left(34r_*+\frac{8r_*^4}{1-r_*^2}\right)B_c
 <0.868 B_c .
 \end{aligned}
\]
This contradicts $B_c>0$. No positive lower bound on $|a-b|$ was used.

\subsection{Completion of the proof}
Every minimizer in the oriented class thus has a double zero. The two-point argument forces its radius to be at least $\mu$, and $h$ attains $\mu$. This proves $A_2=\mu$ and hence \eqref{value} by Section~\ref{candidate}. Equality forces a rotation of $h$ after the possible interchange of values. Conversely, both operations preserve admissibility and radius. This proves Theorem~\ref{main}.\hfill$\square$

\section{Conclusion}
Bergweiler and Eremenko's conjecture asks whether splitting the marked fibres can improve on the radius of the two-puncture covering. Theorem~\ref{main} shows that the minimum remains $\mu$ and that equality forces both fibres to consist of single points. Up to rotation and interchange of $0$ and $1$, the unique extremal is the covering $h$ with its punctures filled in.

The decisive case is that of two distinct zeros and a single $1$-point. The critical point $c$ then plays two roles. The logarithmic derivative estimate locates it relative to the midpoint of the zeros, while variation at $c$ imposes a balance on all three marks. Both estimates contain the factor $|(c-a)(c-b)|$. Cancelling it gives a contradiction independent of the distance between the zeros.

For simultaneous stabilization, the comparison $A_2=\mu<t_*$ separates the effects of two constraints in the disk formulation of the Belgian chocolate problem. Real symmetry alone leaves the minimum unchanged, since the extremal $1-h$ is real-symmetric. Prescribing the nodes $0,\pm it$ rules out equality, since the two $1$-points of every extremal with these multiplicities must coincide. Thus the lower bound supplied by the multiplicities alone is sharp for freely placed nodes and strictly smaller than the threshold for the prescribed configuration.

Proposition~\ref{prop:prescribed} gives an effective algebraic solution to Eremenko's fourth problem for each prescribed degree $n\ge2$. The equality between the exact-degree infimum and the bounded-degree minimum follows from a perturbation preserving the marked fibres.

\medskip\noindent\textbf{Acknowledgments.}\enspace
Generative AI tools assisted in developing and checking the mathematical arguments, performing numerical checks, formalizing the proofs in Lean, and drafting and translating the manuscript.

\begingroup\raggedright

\endgroup
\end{document}